\documentclass[12pt,a4paper]{article}
\usepackage[hmargin=1in,vmargin=0.88in]{geometry}
\usepackage[T1]{fontenc}
\usepackage{lmodern,microtype}
\usepackage{amsmath,amssymb,amsthm}
\usepackage{enumitem,titling,needspace}
\usepackage[hidelinks]{hyperref}

\newtheorem{theorem}{Theorem}[section]
\newtheorem{lemma}[theorem]{Lemma}
\theoremstyle{definition}
\newtheorem*{definition}{Definition}
\theoremstyle{plain}
\title{Three $K_r$-free graphs without a rainbow triangle}
\author{%
  {\small Fei Huang, Ruifang Liu\thanks{Corresponding author: Ruifang Liu.
  Email address: \href{mailto:rfliu@zzu.edu.cn}{rfliu@zzu.edu.cn}}}\\
  {\small School of Mathematics and Statistics, Zhengzhou University,}\\
  {\small Zhengzhou, Henan 450001, People's Republic of China}\\
  {\small Email: \href{mailto:hf@zzu.edu.cn}{hf@zzu.edu.cn};~
  \href{mailto:rfliu@zzu.edu.cn}{rfliu@zzu.edu.cn}.}}
\date{}
\predate{}\postdate{}
\hypersetup{
  pdftitle={Three Kr-free graphs without a rainbow triangle},
  pdfauthor={Fei Huang and Ruifang Liu}
}

\begin{document}
\maketitle

\begin{abstract}
Among triples of graphs on the same $n\ge5$ vertices with no rainbow
triangle, two complete graphs and an empty graph attain the maximum
total of $n(n-1)$ edges. We determine how this changes when each
graph is $K_r$-free, where $r\ge4$. The maximum is
$\max\{3\lfloor n^2/4\rfloor,2\operatorname{ex}(n,K_r)\}$.
In every extremal triple, either all three graphs are the same
balanced complete bipartite graph, or one graph is empty and the
other two are Tur\'an graphs $T_{r-1}(n)$ whose partitions may differ.
Only the first construction is extremal for $r=4$ and only the
second for $r\ge6$. For $r=5$ both are extremal unless
$n\equiv2\pmod4$, when the second falls short by one edge.
If the total is $s$ below the maximum, then $O_r(n\sqrt{s})$ edge
additions and deletions suffice to obtain one of these constructions.
For $r\ge6$, the smallest graph has $O_r(s)$ edges.
Both bounds are sharp up to constant factors, even when $s=o(n^2)$.
\end{abstract}

\noindent\textbf{Keywords.} Graph systems, rainbow triangles, Tur\'an numbers, stability.

\par\smallskip
\noindent\textbf{2020 Mathematics Subject Classification.} Primary 05C35. Secondary 05C15.

\section{Introduction}

Keevash, Saks, Sudakov and Verstra\"ete~\cite{KSSV} asked how large
the total number of edges in $k$ graphs on the same $n$
vertices can be if they contain no rainbow copy of a given graph $F$.
An indexed family of simple graphs on a common vertex set is
called a \emph{graph system}, and its members are called \emph{layers}.
A copy of $F$ in the union of the layers
is \emph{rainbow} if its edges can be assigned to distinct layers
containing them. An edge is counted once in each layer containing it.
For a survey of transversal problems in graph systems, see
Sun, Wang and Wei~\cite{SunWangWei}.

Let $e(F)$ denote the number of edges of $F$. For $k\ge e(F)$, two natural
constructions are to use $e(F)-1$ complete layers and leave the rest
empty, or to repeat the same extremal $F$-free graph in all $k$ layers.
For cliques, Keevash et al.~\cite{KSSV} proved that the larger of
these two totals is the maximum for sufficiently large $n$.
Chakraborti, Kim, Lee, Liu and Seo~\cite{ChakrabortiEtAl} proved
the corresponding result for $4$-colour-critical graphs and for
almost all $r$-colour-critical graphs with $r>4$.
For every $r$-colour-critical graph $F$ with $r\ge5$, Li, Ma and
Zheng~\cite{LiMaZheng} showed that $k$ identical copies of
$T_{r-1}(n)$ attain the maximum when $k\ge 2(r-1)(e(F)-1)/r$
and $n$ is sufficiently large.

Let $G_1,G_2,G_3$ be three graphs on a common set $V$ of $n$ vertices.
A rainbow triangle consists of three distinct vertices $x,y,z$
such that $xy\in E(G_1)$, $yz\in E(G_2)$ and $zx\in E(G_3)$.
Systems with no rainbow triangle are also known as Gallai colouring
templates~\cite{Gallai,FMRdensity}. For such a system,
Frankl~\cite[Theorem~1.4]{Frankl} gave a direct proof that
$e(G_1)+e(G_2)+e(G_3)\le n(n-1)$ for every $n\ge3$. Equality is
attained by two complete graphs and an empty graph. For $n\ge5$,
Frankl also noted that this is the only extremal triple up to
permutation of the layers.

Diwan and Mubayi~\cite[Section~5, p.~12]{DiwanMubayi} asked how
large $\min\{e(G_1),e(G_2),e(G_3)\}$ must be to force a rainbow
triangle. Aharoni et al.~\cite{Aharoni} proved that a rainbow
triangle is forced when every layer has more than
$(26-2\sqrt{7})n^2/81$ edges and that this coefficient is
asymptotically sharp. Falgas-Ravry, Markstr\"om and R\"aty
determined the asymptotic forcing region for the three edge densities
$e(G_i)/\binom n2$. They also studied the corresponding question for
triples of minimum degrees~\cite{FMRdensity,FMRdegree}.
For three nested layers with no rainbow triangle,
Frankl~\cite[Theorem~1.5]{Frankl} proved that the geometric mean of
the three edge counts is at most $\lfloor n^2/4\rfloor$.
He et al.~\cite{HeEtAl} showed that the bound can fail without the
nesting assumption. Their conjecture on the asymptotic maximum of
the product was proved by Falgas-Ravry, Markstr\"om and
R\"aty~\cite{FMRdensity}.

What changes if we also forbid a clique in each layer?
Lu, Ma and Peng~\cite{LuMaPeng} studied this restriction for
rainbow matchings. For sufficiently large $n$, they gave a
condition on the number of edges in each $K_r$-free layer that
guarantees a rainbow matching. We ask how large the total number
of edges in three $K_r$-free layers can be without a rainbow triangle.

Let $T_p(n)$ denote the complete $p$-partite graph on $n$ vertices
whose part sizes differ by at most one, allowing empty parts, and
write $t_p(n)=e(T_p(n))$. By Mantel's theorem~\cite{Mantel},
the maximum number of edges in an $n$-vertex triangle-free graph is
$t_2(n)=\lfloor n^2/4\rfloor$. More generally, Tur\'an's
theorem~\cite{Turan} gives $\operatorname{ex}(n,K_r)=t_{r-1}(n)$,
and the only $K_r$-free graph attaining this bound is $T_{r-1}(n)$
up to isomorphism.

When $n\ge r$, neither complete layer in Frankl's construction is
allowed. Replacing each by a copy of $T_{r-1}(n)$ gives a total
of $2t_{r-1}(n)$ edges. Alternatively, we may take all three layers
to be the same copy of $T_2(n)$. Their union is triangle-free, and
the total is $3t_2(n)$. Can an extremal system have three nonempty
layers whose union contains a triangle?

Fix an integer $r\ge4$. Call a triple $\mathcal G=(G_1,G_2,G_3)$
\emph{admissible} if each layer is $K_r$-free and there is no rainbow
triangle. Put
\[
 W(\mathcal G)=\sum_{i=1}^3 e(G_i),\qquad
 M_r(n)=\max\{W(\mathcal G):\mathcal G\text{ is admissible on }V\}.
\]
An admissible triple attaining $M_r(n)$ is \emph{extremal}.
Replacing two layers by their union and intersection, as in
multicolour Tur\'an problems~\cite{KSSV}, need not preserve admissibility.
Indeed, if the two layers are obtained from the same $K_r$ by deleting
different edges and the third is empty, their union contains a $K_r$.

We consider the following two constructions, up to permutation
of the layers.

\begin{enumerate}[label=\textup{(\Alph*)},leftmargin=2.4em,itemsep=2pt]
\item $G_1=G_2=G_3=T_2(n)$.
\item $G_1$ and $G_2$ are copies of $T_{r-1}(n)$, and $G_3$ is empty.
The partitions of $G_1$ and $G_2$ need not coincide.
\end{enumerate}

Both systems are admissible. In \textup{(A)} the union is bipartite,
and in \textup{(B)} only two layers contain edges. The leading
coefficients of the two totals $3t_2(n)$ and $2t_{r-1}(n)$ are
$3/4$ and $1-1/(r-1)$, respectively. They agree precisely when $r=5$.
In this case the residue of $n$ modulo $4$ determines whether both
constructions are extremal.

\begin{theorem}\label{thm:equality}
Let $r\ge4$ and $n\ge5$. Every extremal system on $n$ vertices
is of type~\textup{(A)} or~\textup{(B)}.
\begin{enumerate}[label=\textup{(\roman*)},leftmargin=2.4em,itemsep=1pt]
\item If $r=4$, or if $r=5$ and $n\equiv2\pmod4$, only
type~\textup{(A)} is extremal.
\item If $r=5$ and $n\not\equiv2\pmod4$, both types~\textup{(A)}
and~\textup{(B)} are extremal.
\item If $r\ge6$, only type~\textup{(B)} is extremal.
\end{enumerate}
In particular,
\[
 M_r(n)=\max\left\{3\left\lfloor\frac{n^2}{4}\right\rfloor,\,
                         2t_{r-1}(n)\right\}.
\]
\end{theorem}

For $r=4$, the clique restriction alone gives $3t_3(n)=n^2+O(1)$,
and forbidding a rainbow triangle alone gives $n(n-1)$. Imposing
both restrictions reduces the maximum to $3\lfloor n^2/4\rfloor$. For $r\ge6$, the two Tur\'an partitions
may be chosen independently. When $r>n$, we recover Frankl's result.

The case $r=5$ illustrates a difficulty in formulating a stability
theorem. If $n\equiv2\pmod4$, a system of type~\textup{(B)} has
only one edge fewer than the maximum. Yet transforming it into
\emph{any} extremal system requires adding at least
$\lfloor n^2/4\rfloor$ edges to the empty layer alone.
Thus even a deficit of one can leave a system at distance
$\Theta(n^2)$ from every extremal system. We therefore allow
both constructions as targets when $r=5$.

By Simonovits' stability theorem~\cite{Simonovits}, every
$K_{p+1}$-free graph with $t_p(n)-o(n^2)$ edges differs from
some copy of $T_p(n)$ in $o(n^2)$ pairs. F\"uredi~\cite{Furedi}
gave a quantitative version. In a graph system, a small total
deficit need not imply that any layer is close to $T_{r-1}(n)$.
Indeed, for $r=4$ each layer of an extremal system has
$\Theta(n^2)$ fewer edges than $T_3(n)$. Our next result bounds the number of changes needed
to obtain one of the two constructions. We count each addition
or deletion separately in each layer.

\begin{theorem}\label{thm:stability}
For every $r\ge4$ there exists a constant $C_r$ such that the
following holds. Let $\mathcal G=(G_1,G_2,G_3)$ be an admissible
system on $n\ge5$ vertices and let $s=M_r(n)-W(\mathcal G)$.
There is a system $\mathcal H=(H_1,H_2,H_3)$ on the same vertex
set satisfying
\begin{equation}\label{eq:stability-bound}
 \sum_{i=1}^3 |E(G_i)\mathbin{\triangle} E(H_i)|\le C_r n\sqrt{s}.
\end{equation}
We may choose $\mathcal H$ as follows.
\begin{enumerate}[label=\textup{(\roman*)},leftmargin=2.4em,itemsep=1pt]
\item If $r=4$, then $\mathcal H$ is of type~\textup{(A)}.
\item If $r=5$, then $\mathcal H$ is of type~\textup{(A)} or~\textup{(B)}.
\item If $r\ge6$, then $\mathcal H$ is of type~\textup{(B)} and
$e(G_j)\le C_r s$ whenever $H_j$ is empty.
\end{enumerate}
For each fixed $r\ge4$, the order $n\sqrt{s}$ in
\eqref{eq:stability-bound} is best possible. For each fixed
$r\ge6$, the order $s$ in \textup{(iii)} is also best possible.
Both assertions hold even for $s=o(n^2)$.
\end{theorem}

In Section~\ref{sec:extremal} we use symmetrization to obtain a
lower bound on the total degree of every vertex in an extremal
system. If some pair belongs to all three layers, we show that
their union is bipartite. Otherwise, we show that one layer is
empty. In each case the equality conditions determine the
extremal systems in Theorem~\ref{thm:equality}.
In Section~\ref{sec:stability} we delete vertices of small total
degree, apply the same distinction to the remaining system and
bound the number of edge changes needed to recover one of the two
constructions.

\section{Characterization of extremal graph systems}\label{sec:extremal}

\subsection{Colour lists and symmetrization}

Let $\mathcal G=(G_1,G_2,G_3)$ be a graph system on $V$.
For a graph $F$, let $N_F(v)$ and $d_F(v)$ denote the neighbourhood
and the degree of $v$ in $F$, respectively. For $u,v\in V$, let
$L(uv)=\{i:uv\in E(G_i)\}$ and $w(uv)=|L(uv)|$. We call $L(uv)$
the \emph{colour list} of $uv$ and $w(uv)$ its \emph{multiplicity}.
In particular, $L(vv)=\varnothing$. The total degree of $v$ is
\[
 d(v)=\sum_{i=1}^3 d_{G_i}(v)=\sum_{u\in V}w(uv).
\]
For $U\subseteq V$, write $\mathcal G[U]=(G_1[U],G_2[U],G_3[U])$.

\begin{lemma}\label{lem:lists}
Let $a,b,c$ be three distinct vertices of a graph system
$\mathcal G=(G_1,G_2,G_3)$ with no rainbow triangle. If $L(ab)$, $L(ac)$ and $L(bc)$ are nonempty,
then the following hold.
\begin{enumerate}[label=\textup{(\roman*)},nosep]
\item If $|L(ab)|,|L(ac)|\ge2$, then $L(ab)=L(ac)$ is a two-element
set containing $L(bc)$.
\item If $|L(ab)|=3$, then $L(ac)$ and $L(bc)$ are equal singletons.
\end{enumerate}
\end{lemma}
\begin{proof}
To prove \textup{(i)}, let $\alpha$ be any colour in $L(bc)$.
Since $|L(ab)|,|L(ac)|\ge2$, both lists still contain a colour
after $\alpha$ is removed. If we could choose distinct colours
from $L(ab)\setminus\{\alpha\}$ and $L(ac)\setminus\{\alpha\}$,
then these two colours together with $\alpha$ would give a rainbow
triangle. Hence both sets consist of the same single colour,
say $\beta$. Since both original lists have size at least two,
each must also contain $\alpha$. Thus $L(ab)=L(ac)=\{\alpha,\beta\}$.
As $\alpha$ was arbitrary, this common list contains $L(bc)$.

To prove \textup{(ii)}, suppose that we can choose distinct colours
from $L(ac)$ and $L(bc)$. Since $L(ab)=\{1,2,3\}$, we may use the
remaining colour on $ab$, giving a rainbow triangle. Thus every
colour in $L(ac)$ equals every colour in $L(bc)$. As both lists
are nonempty, they are equal singletons.
\end{proof}

In Zykov's symmetrization~\cite{Zykov}, the neighbourhood of a
vertex is replaced by that of a nonadjacent vertex. See also
Gerbner and Patk\'os~\cite[Section~5]{GerbnerPatkos}. We apply
the operation in all three layers simultaneously. We allow the
two vertices to be adjacent in some layers and delete the edge
between them in each such layer.

\begin{definition}
Let $x,y$ be distinct vertices of $\mathcal G$. For $i\in\{1,2,3\}$,
obtain $G_i'$ from $G_i$ by deleting all edges incident with $x$
and joining $x$ to every vertex in $N_{G_i}(y)\setminus\{x\}$.
We say that $\mathcal G'=(G_1',G_2',G_3')$ is obtained from
$\mathcal G$ by \emph{symmetrizing $x$ to $y$}.
\end{definition}

Let $L'$ denote the colour lists in $\mathcal G'$. Since
$y\notin N_{G_i}(y)$ for each $i$, the pair $xy$ is absent from
all three new layers. For every
$z\in V\setminus\{x,y\}$, we have $xz\in E(G_i')$ if and only if
$yz\in E(G_i)$. Thus
\[
 L'(xy)=\varnothing,\qquad L'(xz)=L(yz)
 \quad\text{for every }z\in V\setminus\{x,y\}.
\]
All pairs not containing $x$ retain their lists.

\begin{lemma}\label{lem:symmetrization}
Let $\mathcal G$ be an extremal system on $n$ vertices.
\begin{enumerate}[label=\textup{(\roman*)},leftmargin=2.2em,itemsep=1pt]
\item For any two distinct vertices $x,y$, we have
$d(y)-d(x)\le w(xy)$. If $w(xy)=0$, then $d(x)=d(y)$ and
symmetrizing $x$ to $y$ preserves extremality.
\item For every $x\in V$, we have $d(x)\ge3(n-1)/2$.
If $d(x)=3(n-1)/2$ for some $x\in V$, then
$d(y)=d(x)+w(xy)$ for every $y\ne x$.
\item If $x,y,z$ are distinct vertices and
$L(xy)=L(xz)=\varnothing$, then $L(yz)=\varnothing$.
\end{enumerate}
\end{lemma}
\begin{proof}
Let $\mathcal G'$ be obtained from $\mathcal G$ by symmetrizing
$x$ to $y$. We first show that $\mathcal G'$ is admissible.
Suppose that a layer of $\mathcal G'$ contains a copy of $K_r$
or that $\mathcal G'$ contains a rainbow triangle. Since only
pairs containing $x$ can change their lists, the copy of $K_r$
or the rainbow triangle must contain $x$. It cannot contain $y$,
as $L'(xy)=\varnothing$. For each other vertex $z$ of this
clique or triangle, $L'(xz)=L(yz)$, and all pairs avoiding $x$
are unchanged. Replacing $x$ by $y$ therefore gives
a copy of $K_r$ in the same layer of $\mathcal G$ or a rainbow
triangle in $\mathcal G$, a contradiction.

The operation deletes $d(x)$ edges and adds $d(y)-w(xy)$ edges
in total. The term $w(xy)$ is subtracted because $x$ is excluded
from the neighbourhood of $y$ when the new edges are added.
By extremality,
\[
 0\ge W(\mathcal G')-W(\mathcal G)=d(y)-w(xy)-d(x).
\]
Thus $d(y)-d(x)\le w(xy)$. If $w(xy)=0$, we have $d(y)\le d(x)$,
and interchanging $x$ and $y$ gives the reverse inequality.
Hence $d(x)=d(y)$ and $W(\mathcal G')=W(\mathcal G)$, proving \textup{(i)}.

To prove \textup{(ii)}, fix $x\in V$. Summing the inequalities
$d(y)\le d(x)+w(xy)$ over all $y\ne x$ and adding $d(x)$, we obtain
\[
 2W(\mathcal G)=d(x)+\sum_{y\ne x}d(y)
 \le n d(x)+\sum_{y\ne x}w(xy)=(n+1)d(x).
\]
Since construction~\textup{(A)} is admissible, we have
\[
 (n+1)d(x)\ge2W(\mathcal G)
 \ge6\left\lfloor\frac{n^2}{4}\right\rfloor
 \ge\frac{3(n^2-1)}{2}.
\]
Thus $d(x)\ge3(n-1)/2$. If $d(x)=3(n-1)/2$ for this fixed $x$,
then $(n+1)d(x)=3(n^2-1)/2$, so $2W(\mathcal G)=(n+1)d(x)$.
Since a strict inequality in any summand would make the sum strict,
$d(y)=d(x)+w(xy)$ for every $y\ne x$. This proves \textup{(ii)}.

Finally, suppose that $L(xy)=L(xz)=\varnothing$. By \textup{(i)},
$d(x)=d(y)=d(z)$. Symmetrize $y$ to $x$ and let $d'$ denote the
total degrees in the resulting system. Since $xz$ remains absent
from all layers and the new system is extremal, \textup{(i)} gives
$d'(x)=d'(z)$. On the other hand, no list at $x$ has changed, and
the only list at $z$ that can change is that of $yz$. Its new
value is $L(xz)=\varnothing$. Consequently,
\[
 d(x)=d'(x)=d'(z)=d(z)-w(yz).
\]
Since $d(x)=d(z)$, we have $w(yz)=0$, proving \textup{(iii)}.
\end{proof}

\subsection{Proof of Theorem~\ref{thm:equality}}

\begin{lemma}\label{lem:structure}
Let $\mathcal G=(G_1,G_2,G_3)$ be an extremal system on $n\ge5$
vertices, where $r\ge4$. Then the following hold.
\begin{enumerate}[label=\textup{(\roman*)},leftmargin=2.2em,itemsep=1pt]
\item If $w(uv)=3$ for some pair $u,v$, then
$G_1\cup G_2\cup G_3$ is bipartite.
\item If $w(uv)\le2$ for every pair $u,v$, then one of the three
layers is empty.
\end{enumerate}
\end{lemma}
\begin{proof}
To prove \textup{(i)}, let $u,v$ be two vertices with $w(uv)=3$.
We first show that $u$ and $v$ have no common neighbour in the
union of the three layers. For every $x\in V\setminus\{u,v\}$,
if $L(ux)$ and $L(vx)$ are both nonempty, then they are equal
singletons by Lemma~\ref{lem:lists}(ii). Hence
$w(ux)+w(vx)\le3$, with equality only when one of the two
multiplicities is three and the other is zero.

Let $Z$ consist of the vertices $x\in V\setminus\{u,v\}$ for
which $w(ux)+w(vx)<3$. Each vertex in $Z$ contributes at least
one to the sum below, and each vertex outside $Z\cup\{u,v\}$
contributes zero. Since $uv$ contributes six to $d(u)+d(v)$, we have
\begin{equation}\label{eq:exception}
 |Z|\le\sum_{x\notin\{u,v\}}\bigl(3-w(ux)-w(vx)\bigr)
 =3n-d(u)-d(v).
\end{equation}
By Lemma~\ref{lem:symmetrization}(ii), both $d(u)$ and $d(v)$
are at least $3(n-1)/2$. They cannot both equal this lower bound,
since equality at $u$ would give $d(v)=d(u)+3$. Thus
$d(u)+d(v)>3(n-1)$, and \eqref{eq:exception} gives $|Z|\le2$.

Suppose that $x$ is a common neighbour of $u$ and $v$. Then
$w(ux)=w(vx)=1$ and $x\in Z$. We claim that $w(xy)\le1$ for
every $y\in V\setminus Z$. This holds for $y=u,v$. For any other such
$y$, either $w(uy)=3$ or $w(vy)=3$. In the former case, if
$L(xy)\ne\varnothing$, then Lemma~\ref{lem:lists}(ii) applied
to $u,x,y$ gives $w(xy)=1$, since $L(ux)\ne\varnothing$.
The latter case follows in the same way with $v$ in place of $u$.
Counting the contributions to $d(x)$ from $V\setminus Z$ and
$Z\setminus\{x\}$ separately, we obtain
\[
 \frac{3(n-1)}2\le d(x)\le n-|Z|+3(|Z|-1)\le n+1.
\]
The inequality $3(n-1)/2\le n+1$ gives $n\le5$. Thus $n=5$,
and both ends of the displayed chain equal six. In particular,
$d(x)=6$ and $n-|Z|+3(|Z|-1)=n+1$, so $|Z|=2$.
Now equality holds in Lemma~\ref{lem:symmetrization}(ii)
at $x$, so $d(u)=d(v)=d(x)+1=7$. But \eqref{eq:exception} gives
$|Z|\le15-7-7=1$, a contradiction.

Let $X=\{x\in V:L(ux)=\varnothing\}$ and
$Y=\{x\in V:L(vx)=\varnothing\}$. In particular, $u\in X$ and
$v\in Y$. Since $u$ and $v$ have no common neighbour in the union,
every $x\notin\{u,v\}$ belongs to $X$ or $Y$. Thus $X\cup Y=V$.
If $x\in X\cap Y$, then $x\notin\{u,v\}$ since $w(uv)=3$.
As $L(xu)=L(xv)=\varnothing$, Lemma~\ref{lem:symmetrization}(iii) gives $L(uv)=\varnothing$,
a contradiction. Thus $X\cap Y=\varnothing$. By definition, $u$
has no neighbour in $X$. For distinct $x,y\in X\setminus\{u\}$,
we have $L(ux)=L(uy)=\varnothing$, so the same lemma gives
$L(xy)=\varnothing$. Hence $X$ is independent in every layer.
Similarly, $Y$ is independent in every layer. Thus $(X,Y)$ is a
bipartition of $G_1\cup G_2\cup G_3$, proving \textup{(i)}.

To prove \textup{(ii)}, suppose that $w(uv)\le2$ for every pair $u,v$.
Let $D$ be the graph on $V$ whose edges are the pairs of
multiplicity two. Of the $n-1$ pairs incident with $v$, precisely
$d_D(v)$ contribute two to $d(v)$ and all others contribute at
most one. Thus $d(v)\le 2d_D(v)+n-1-d_D(v)=n-1+d_D(v)$.
By Lemma~\ref{lem:symmetrization}(ii),
\begin{equation}\label{eq:exact-double}
 d_D(v)\ge d(v)-(n-1)\ge(n-1)/2
 \quad\text{for every }v\in V.
\end{equation}

We first show that any two edges of $D$ with a common vertex
have the same list. Suppose that at some vertex $v$ there are
at least two distinct lists on the edges of $D$ incident with $v$.
Partition $N_D(v)$ according to the lists $L(vx)$, and let $A$
be a smallest part. Then $|A|\le d_D(v)/2$. Fix $x\in A$.
For every $y\in N_D(v)\setminus A$, the lists $L(vx)$ and
$L(vy)$ are distinct two-element sets. If $L(xy)$ were nonempty,
Lemma~\ref{lem:lists}(i) would give $L(vx)=L(vy)$. Thus none of the
$d_D(v)-|A|$ vertices in $N_D(v)\setminus A$ contributes to $d(x)$.
Each remaining vertex other than $x$ contributes at most two.
Using $2|A|\le d_D(v)$ and then \eqref{eq:exact-double}, we obtain
\[
 d(x)\le2\bigl(n-1-d_D(v)+|A|\bigr)
 \le2(n-1)-d_D(v)\le3(n-1)-d(v).
\]
Hence $d(x)+d(v)\le3(n-1)$. Since each term is at least
$3(n-1)/2$, both must equal $3(n-1)/2$.
But Lemma~\ref{lem:symmetrization}(ii) now gives
$d(v)=d(x)+w(xv)=d(x)+2$, a contradiction.

Each component of $D$ contains a vertex and all its neighbours,
so by \eqref{eq:exact-double} it has at least $1+(n-1)/2$ vertices.
Two such components would have at least $n+1$ vertices in total.
Thus $D$ is connected. Any two edges of $D$ can therefore be joined
by a sequence of edges in which consecutive edges share a vertex.
It follows that all edges of $D$ have the same list. Relabelling the layers if necessary, we may
assume that this list is $\{1,2\}$.

Suppose that $uv\in E(G_3)$. Since no two-element list contains
colour $3$ and $w(uv)\le2$, we have $L(uv)=\{3\}$.
Thus $uv\notin E(D)$. Both $N_D(u)$ and $N_D(v)$
are contained in $V\setminus\{u,v\}$, whereas
\[
 |N_D(u)|+|N_D(v)|\ge n-1>n-2.
\]
Thus $u$ and $v$ have a common neighbour $x$ in $D$. Since
$L(ux)=L(vx)=\{1,2\}$ and $L(uv)=\{3\}$, the vertices $u,v,x$
form a rainbow triangle. This contradiction shows that $G_3$ is
empty, proving \textup{(ii)}.
\end{proof}

\begin{proof}[Proof of Theorem~\ref{thm:equality}]
Let $\mathcal G=(G_1,G_2,G_3)$ be an extremal system. Constructions
\textup{(A)} and \textup{(B)} are admissible, so
\[
 W(\mathcal G)=M_r(n)\ge\max\{3t_2(n),\,2t_{r-1}(n)\}.
\]

Suppose first that $w(uv)=3$ for some pair $u,v$. By
Lemma~\ref{lem:structure}(i), the union $G_1\cup G_2\cup G_3$
has a bipartition $(X,Y)$. Every edge of each layer joins $X$
to $Y$, so $e(G_i)\le |X||Y|$ for $i=1,2,3$. Hence
\[
 3t_2(n)\le W(\mathcal G)=\sum_{i=1}^3 e(G_i)
 \le 3|X||Y|\le3t_2(n).
\]
Equality holds throughout. In particular,
$(|X|-|Y|)^2=n^2-4|X||Y|=n^2-4\lfloor n^2/4\rfloor\le1$,
so the two parts differ in size by at most one.
Also, if any layer missed even one pair between $X$ and $Y$,
the sum would be less than $3|X||Y|$. Hence all three layers
are the same complete bipartite graph with parts $X,Y$, and
$\mathcal G$ is of type~\textup{(A)}.

Suppose now that $w(uv)\le2$ for every pair $u,v$. By
Lemma~\ref{lem:structure}(ii), we may assume that $G_3$ is empty.
Since both $G_1$ and $G_2$ are $K_r$-free, Tur\'an's theorem gives
\[
 2t_{r-1}(n)\le W(\mathcal G)=e(G_1)+e(G_2)\le2t_{r-1}(n).
\]
Each summand is at most $t_{r-1}(n)$, so both must attain this
bound. By the equality case of
Tur\'an's theorem, both $G_1$ and $G_2$ are copies of $T_{r-1}(n)$.
Their partitions need not coincide. Hence $\mathcal G$ is of
type~\textup{(B)}.

We have proved that every extremal system has type~\textup{(A)}
or~\textup{(B)}. Consequently, $M_r(n)$ equals one of the two totals.
Since it is at least as large as both, we obtain
\[
 M_r(n)=\max\{3t_2(n),\,2t_{r-1}(n)\}.
\]
It remains to determine when each construction attains this maximum.
For an integer $p\ge2$, write $n=pq+h$ with $0\le h<p$.
Then $T_p(n)$ has $h$ parts of size $q+1$ and $p-h$ parts of
size $q$. Of the $n^2$ ordered pairs of vertices, those in distinct
parts count each edge twice. Hence
\begin{equation}\label{eq:turan}
 2t_p(n)=n^2-h(q+1)^2-(p-h)q^2
 =\left(1-\frac1p\right)n^2-\frac{h(p-h)}p.
\end{equation}
For $p=4$, the correction term $h(4-h)/4$ is $0,3/4,1,3/4$
for $h=0,1,2,3$, respectively. Since $3t_2(n)$ equals $3n^2/4$
for even $n$ and $3(n^2-1)/4$ for odd $n$, we obtain
\[
 3t_2(n)-2t_4(n)=
 \begin{cases}1&\text{if }n\equiv2\pmod4,\\0&\text{otherwise}.\end{cases}
\]
For $n\ge5$, \eqref{eq:turan} also gives
\[
 2t_3(n)\le\frac{2n^2}{3}<\frac{3(n^2-1)}4\le3t_2(n),
 \qquad
 2t_5(n)\ge\frac{4n^2-6}{5}>\frac{3n^2}{4}\ge3t_2(n).
\]
Here $h(5-h)\le6$ for $0\le h<5$, and the strict inequalities
follow from $n^2>9$ and $n^2>24$, respectively. Also,
$t_p(n)\le t_{p+1}(n)$, since adding an empty part gives a
$(p+1)$-partition with the same number of crossing pairs.

It follows that $3t_2(n)>2t_{r-1}(n)$ when $r=4$ and
$3t_2(n)<2t_{r-1}(n)$ when $r\ge6$. For $r=5$ the two totals
agree unless $n\equiv2\pmod4$, in which case the first exceeds
the second by one. Since every extremal system has one of the two
forms, these comparisons prove \textup{(i)}--\textup{(iii)}.
\end{proof}

\section{Quantitative stability for near-extremal graph systems}\label{sec:stability}

\subsection{Systems with large minimum total degree}

We again distinguish the two cases in Lemma~\ref{lem:structure}.
We replace extremality by a lower bound on the total degree of
each vertex. When some pair has multiplicity three, we obtain
a balanced partition with few edges inside its two parts.
When all multiplicities are at most two, we show that one layer is
still empty.

\begin{lemma}\label{lem:triple}
Let $\mathcal G$ be an admissible system on $n$ vertices, and let
$u,v$ be two vertices with $w(uv)=3$. Then $d(u)+d(v)\le3n$.
If $d(x)\ge3n/2-t$ for every $x\in V$, where $t\ge0$, then
$\mathcal G$ can be transformed into a system of type~\textup{(A)}
by adding or deleting at most $15nt$ edges in total.
\end{lemma}
\begin{proof}
Let $A=\{x\in V:w(vx)=3\}$, $B=\{x\in V:w(ux)=3\}$ and
$Z=V\setminus(A\cup B)$. In particular, $u\in A$ and $v\in B$.
If $x\notin\{u,v\}$ is adjacent to both $u$ and $v$ in the union,
then $w(ux)=w(vx)=1$ by Lemma~\ref{lem:lists}(ii). Thus
$w(ux)=0$ for every $x\in A$ and $w(vx)=0$ for every $x\in B$.
It follows that $A\cap B=\varnothing$ and $w(ux)+w(vx)=3$
on $A\cup B$. For $x\in Z$, neither multiplicity exceeds two,
and if both are positive, both equal one. Thus
\[
 d(u)+d(v)=\sum_{x\in V}\bigl(w(ux)+w(vx)\bigr)
 \le3(n-|Z|)+2|Z|=3n-|Z|.
\]
This proves the first assertion. Now assume $d(x)\ge3n/2-t$
for all $x\in V$. Then $3n-2t\le d(u)+d(v)$, so $|Z|\le2t$.

Suppose that $x,y\in A$ and $xy\in E(G_i)$. Since both $vx$
and $vy$ belong to all three layers, we can assign them the two
colours other than $i$ and obtain a rainbow triangle. Thus $A$ is
independent in every layer. The same argument with $u$ in place
of $v$ shows that $B$ is independent in every layer.

Since $u\in A$ and $v\in B$, we have
$d(u)\le3(n-|A|)$ and $d(v)\le3(n-|B|)$. It follows that
$|A|,|B|\le n/2+t/3$. We may assume that $|A|\ge |B|$.
Then $|B|\le\lfloor n/2\rfloor$ since $A$ and $B$ are disjoint.
If $|A|>\lceil n/2\rceil$, transfer the excess vertices from $A$
to $Z$. This moves at most $t/3$ vertices, so $|Z|\le 7t/3$.
We now have $|A|\le\lceil n/2\rceil$ and $|B|\le\lfloor n/2\rfloor$.
Since $|A|+|Z|=n-|B|\ge\lceil n/2\rceil$, we can form $X$ by
adding $\lceil n/2\rceil-|A|$ vertices of $Z$ to $A$. Then
$Y=V\setminus X$ contains $B$ and has size $\lfloor n/2\rfloor$.

Let $I$ count the edges within $X$ or within $Y$ over all three
layers. Since $X\setminus Z$ and $Y\setminus Z$ are independent
in every layer, each such edge has an end in $Z$. Thus
$I\le3n|Z|\le7nt$. After deleting these $I$ edges, exactly
$W(\mathcal G)-I$ edges remain between the two parts. To obtain
the same complete bipartite graph in all three layers, we add the
missing edges between the parts. Since
$3t_2(n)\le3n^2/4$ and $W(\mathcal G)=\frac12\sum_{x\in V}d(x)
\ge3n^2/4-nt/2$, the total number of changes satisfies
\[
 I+3t_2(n)-\bigl(W(\mathcal G)-I\bigr)
 \le 2I+nt/2\le15nt.
 \qedhere
\]
\end{proof}

\begin{lemma}\label{lem:double}
Let $\mathcal G$ be an admissible system on $n\ge1$ vertices and
let $p=r-1$. Suppose that $w(uv)\le2$ for every pair $u,v$ and that
$d(v)\ge3n/2-t$ for every $v\in V$, where $0\le t\le n/(100p)$.
Then one of the three layers is empty.
\end{lemma}
\begin{proof}
Let $D$ be the graph on $V$ in which $uv\in E(D)$ if and only if
$w(uv)=2$. Each neighbour of $v$ in $D$ contributes two to $d(v)$,
and every other vertex contributes at most one. Thus
$d(v)\le n-1+d_D(v)$, and hence
\begin{equation}\label{eq:doubledegree}
 d_D(v)\ge d(v)-n+1\ge n/2-t+1.
\end{equation}

As in the proof of Lemma~\ref{lem:structure}(ii), we first show that
any two edges of $D$ with a common vertex have the same list.
Here we use the $K_r$-free condition to account for the term $t$
in the degree bound. Suppose that the edges of $D$ incident with
some vertex $v$ have at least two distinct lists.
Partition $N_D(v)$ according to the lists $L(vx)$, and let $A$
be a smallest part. Then $0<|A|\le d_D(v)/2$. For $x\in A$ and
$y\in N_D(v)\setminus A$, the lists $L(vx)$ and $L(vy)$ are
distinct two-element sets. If $L(xy)$ were nonempty,
Lemma~\ref{lem:lists}(i) would force $L(vx)=L(vy)$. Thus
$L(xy)=\varnothing$. For distinct $x,y\in A$, the same lemma
gives $L(xy)\subseteq L(vx)$ whenever $L(xy)\ne\varnothing$.
Since $L(vx)$ is the same two-element set for every $x\in A$,
only the two corresponding layers can contain edges within $A$.
Both are $K_{p+1}$-free, so Tur\'an's theorem gives $W(\mathcal G[A])\le2t_p(|A|)\le(1-1/p)|A|^2$.

In the sum of the total degrees over $A$, each edge within $A$
is counted twice. There are no edges from $A$ to $N_D(v)\setminus A$
in any layer, and each pair between $A$ and $V\setminus N_D(v)$
contributes at most two. Dividing by $|A|$ gives
\[
\begin{aligned}
 \frac{1}{|A|}\sum_{x\in A}d(x)
 &\le \frac{2W(\mathcal G[A])}{|A|}+2\bigl(n-d_D(v)\bigr)\\
 &\le 2(1-1/p)|A|+2\bigl(n-d_D(v)\bigr)\\
 &\le 2n-(1+1/p)d_D(v)\\
 &\le \frac{3n}{2}-\frac{n}{2p}+(1+1/p)t
 <\frac{3n}{2}-t.
\end{aligned}
\]
Here we used $2|A|\le d_D(v)$, then \eqref{eq:doubledegree},
and finally $(2+1/p)t<n/(2p)$, since $t\le n/(100p)$.
This contradicts the lower bound on every $d(x)$ for $x\in A$.

We next show that $D$ is connected. By \eqref{eq:doubledegree},
$D$ has no isolated vertices. Since any two edges with a common
vertex have the same list, all edges in a given component of $D$
have the same two-element list. Thus the component is a subgraph
of a $K_r$-free layer. If its vertex set is $U$, then its average
degree is at most $(1-1/p)|U|$ by Tur\'an's theorem. On the other
hand, every vertex in $U$ has all its $D$-neighbours in $U$,
so its degree in the component is at least $n/2-t+1$.
Since $t<n/(2p)$, we have
\[
 (1-1/p)|U|\ge n/2-t+1>(1-1/p)n/2.
\]
Thus every component contains more than $n/2$ vertices, proving
that $D$ is connected.

Relabel the layers so that $L(xy)=\{1,2\}$ for every $xy\in E(D)$.
It remains to show that $G_3$ is empty. Suppose that $uv\in E(G_3)$.
Since every pair of multiplicity two has list $\{1,2\}$, we have
$L(uv)=\{3\}$. Let $X=N_D(u)$ and $Y=N_D(v)$. Since $uv\notin E(D)$,
both sets lie in $V\setminus\{u,v\}$. If $z\in X\cap Y$,
we can use colours $1,2,3$ on $uz,vz,uv$, respectively. Thus
$X\cap Y=\varnothing$. By \eqref{eq:doubledegree}, both sets have
size at least $n/2-t$. Since their sizes sum to at most $n$,
\[
 |X|,|Y|\le n/2+t,\qquad |V\setminus(X\cup Y)|\le2t.
\]

We claim that if $x\in X$, $y\in Y$ and $xy\in E(D)$, then
$L(uy)=\varnothing$. Indeed, if $L(uy)$ contains colour $1$ or
$2$, use that colour on $uy$, the other on $vy$ and colour $3$
on $uv$. If $3\in L(uy)$, use colours $1$ and $2$ on $ux$ and
$xy$, respectively, and colour $3$ on $uy$. Both choices give a
rainbow triangle, proving the claim.

Each neighbour of $u$ in the union contributes one to $d(u)$,
and those in $X$ contribute one more. Thus $u$ has $d(u)-|X|$
neighbours in the union. By the claim, for each $x\in X$ all
vertices of $N_D(x)\cap Y$ are among the non-neighbours of $u$
other than $u$ itself. Hence
\[
 |N_D(x)\cap Y|
 \le n-1-\bigl(d(u)-|X|\bigr)
 \le n-1-(3n/2-t)+(n/2+t)\le2t.
\]

Since $D[X]\subseteq G_1[X]$ is $K_{p+1}$-free, its average degree
is at most $2t_p(|X|)/|X|\le(1-1/p)|X|$ by Tur\'an's theorem.
Choose $x\in X$ with degree in $D[X]$ at most this average. Counting
its neighbours in $X$, in $Y$ and outside $X\cup Y$, we obtain
\[
 d_D(x)\le(1-1/p)|X|+2t+2t
 \le\frac n2-\frac{n}{2p}+5t<\frac n2-t,
\]
where the last inequality follows from $6t<n/(2p)$. This
contradicts \eqref{eq:doubledegree}. Hence $G_3$ is empty.
\end{proof}

\subsection{Proof of Theorem~\ref{thm:stability}}

After deleting vertices of small total degree, we apply
Lemmas~\ref{lem:triple} and~\ref{lem:double} to the remaining system.
If one layer is empty, we use the following consequence of
F\"uredi's theorem for each of the other two layers. We include
the balancing argument for completeness (see the discussion after
Corollary~2 in~\cite{Furedi}).

\begin{lemma}\label{lem:balance}
Let $p\ge2$ and let $F$ be a $K_{p+1}$-free graph on $n$ vertices
with $t_p(n)-t$ edges. Then there is a copy $T$ of $T_p(n)$ on
the same vertex set such that $|E(F)\mathbin{\triangle} E(T)|=O_p(n\sqrt t)$.
\end{lemma}
\begin{proof}
If $t=0$, the result follows from the equality case of Tur\'an's
theorem. Suppose that $t\ge1$. By F\"uredi's
theorem~\cite[Theorem~1]{Furedi}, we can delete at most $t$ edges
from $F$ to obtain a $p$-partite graph with at least $t_p(n)-2t$
edges. We keep all vertices, allowing isolated vertices and empty
parts. Adding the missing edges between the parts requires at most
$2t$ further changes, since a complete $p$-partite graph on $n$
vertices has at most $t_p(n)$ edges.

Let $a_1,\ldots,a_p$ be the sizes of these parts. The resulting
complete $p$-partite graph has $(n^2-\sum_i a_i^2)/2$ edges.
Since this number is at least $t_p(n)-2t$, we have
$\sum_i a_i^2\le n^2-2t_p(n)+4t$. Writing $n=pq+h$ with $0\le h<p$,
we get $n^2-2t_p(n)=n^2/p+h(p-h)/p$ by \eqref{eq:turan}.
Since $\sum_i a_i=n$, we obtain
\[
 \sum_{i=1}^p(a_i-n/p)^2
 =\sum_{i=1}^p a_i^2-n^2/p
 \le4t+h(p-h)/p\le4t+p/4.
\]
Choose integers $b_1,\ldots,b_p$ summing to $n$, each equal to
$\lfloor n/p\rfloor$ or $\lceil n/p\rceil$. Since $|b_i-n/p|<1$,
the triangle inequality and the Cauchy--Schwarz inequality give
\[
 \sum_{i=1}^p|a_i-b_i|
 \le\sum_{i=1}^p|a_i-n/p|+p
 \le\sqrt{p(4t+p/4)}+p=O_p(\sqrt t).
\]
As long as some part is too large, another must be too small,
since $\sum_i a_i=\sum_i b_i=n$. Moving one vertex from the former
to the latter reduces the sum of absolute differences by two.
Thus $O_p(\sqrt t)$ moves suffice, each changing at most $n-1$
edges incident with the vertex moved. Including the initial deletions
and additions, the total number of changes is at most
$3t+O_p(n\sqrt t)=O_p(n\sqrt t)$, since $t\le n^2$.
\end{proof}

\begin{proof}[Proof of Theorem~\ref{thm:stability}]
Let $p=r-1$. If $s=0$, Theorem~\ref{thm:equality} allows us to
take $\mathcal H=\mathcal G$. If $\sqrt{s}>n/(1000p)$, choose
any system $\mathcal H$ of the required type. The two systems
differ in at most $3\binom n2$ edges, and no layer has more than
$\binom n2$ edges. Since $n<1000p\sqrt{s}$, these bounds are
$O_r(n\sqrt{s})$ and $O_r(s)$, respectively. We may therefore
assume that $1\le\sqrt{s}\le n/(1000p)$. In particular, $n\ge1000p$.

Our aim is to delete a small number of vertices so that the
remaining system satisfies the degree hypotheses of
Lemmas~\ref{lem:triple} and~\ref{lem:double}. Starting with $U=V$,
write $s(U)=M_r(|U|)-W(\mathcal G[U])$ and let $d_U(v)$ be the
total degree of $v$ in $\mathcal G[U]$.
Each induced system is admissible, so $s(U)\ge0$, with $s(V)=s$.
Deleting $v\in U$ removes exactly $d_U(v)$ edges. Substituting
$W(\mathcal G[U\setminus\{v\}])=W(\mathcal G[U])-d_U(v)$ into
the definition of $s(U\setminus\{v\})$ gives
\begin{equation}\label{eq:deletion}
 s(U)-s(U\setminus\{v\})=M_r(|U|)-M_r(|U|-1)-d_U(v).
\end{equation}
The deletion thresholds use the original deficit $s$. If each
deletion decreases $s(U)$ by at least $a>0$, then after $k$
deletions we have $0\le s(U)\le s-ka$, so $k\le s/a$. We delete vertices only while $|U|>n/2$, so $|U|-1\ge5$
and Theorem~\ref{thm:equality} applies to both terms in
\eqref{eq:deletion}. In each case the decrease in $s(U)$ will
ensure that the process stops before $|U|$ falls to $n/2$.

\emph{Case 1. $r\in\{4,5\}$.}
By Theorem~\ref{thm:equality}, $M_r(|U|)=3t_2(|U|)$. Deleting a
vertex from a largest part of $T_2(|U|)$ removes $\lfloor |U|/2\rfloor$
edges and leaves $T_2(|U|-1)$. Thus
$M_r(|U|)-M_r(|U|-1)=3\lfloor |U|/2\rfloor$.
Starting with $U=V$, delete a vertex $v$ whenever
$d_U(v)<3\lfloor |U|/2\rfloor-\sqrt{s}$. By \eqref{eq:deletion},
each deletion decreases $s(U)$ by more than $\sqrt{s}$. Since
the total decrease is at most $s$, fewer than $s/\sqrt{s}=\sqrt{s}$
vertices are deleted. In particular, $|U|>n/2$ when the process
stops, so no remaining vertex meets the deletion criterion.
Using $\lfloor |U|/2\rfloor\ge(|U|-1)/2$ and $\sqrt{s}\ge1$, we get
\[
 d_U(v)\ge3\lfloor |U|/2\rfloor-\sqrt{s}
 \ge3|U|/2-3/2-\sqrt{s}\ge3|U|/2-3\sqrt{s}
 \quad(v\in U).
\]
Moreover, $3\sqrt{s}\le3n/(1000p)<|U|/(100p)$.

If some pair in $U$ belongs to all three layers, then
Lemma~\ref{lem:triple} with $t=3\sqrt{s}$ gives a system of
type~\textup{(A)} on $U$ after at most $45|U|\sqrt{s}$ changes.
Otherwise, Lemma~\ref{lem:double} with the same value of $t$ shows
that one layer of $\mathcal G[U]$ is empty. This is possible only
when $r=5$. Indeed, if $r=4$, then $p=3$ and
$3\sqrt{s}<|U|/(100p)<|U|/6$. Summing the degree bounds and
applying Tur\'an's theorem to the two other layers gives the
contradiction
\[
 \frac{2|U|^2}{3}
 <\frac{|U|}{2}\left(\frac{3|U|}{2}-3\sqrt{s}\right)
 \le W(\mathcal G[U])\le2t_3(|U|)\le\frac{2|U|^2}{3}.
\]

\emph{Case 2. $r\ge6$.}
By Theorem~\ref{thm:equality}, $M_r(|U|)=2t_p(|U|)$. Deleting a
vertex from a largest part of $T_p(|U|)$ removes
$|U|-\lceil |U|/p\rceil$ edges and leaves a copy of
$T_p(|U|-1)$. Since $\lceil |U|/p\rceil\le |U|/5+1$, we have
\[
 M_r(|U|)-M_r(|U|-1)
 =2\bigl(|U|-\lceil |U|/p\rceil\bigr)
 \ge\frac85|U|-2.
\]
Starting with $U=V$, delete a vertex $v$ whenever $d_U(v)\le3|U|/2$.
By \eqref{eq:deletion}, each deletion decreases $s(U)$ by at least
\[
 \frac85|U|-2-\frac32|U|=\frac{|U|}{10}-2\ge\frac n{40},
\]
where the last inequality follows from $|U|>n/2$ and $n\ge1000p$.
The total decrease is at most $s$, so at most $40s/n$ vertices
are deleted. Since $s\le n^2/(1000p)^2$, this is less than $n/2$.
Thus the process stops with every remaining total degree greater than
$3|U|/2$. If $w(uv)=3$ for some $u,v\in U$, then
$d_U(u)+d_U(v)>3|U|$, contrary to Lemma~\ref{lem:triple}.
Thus every pair in $U$ has multiplicity at most two.
By Lemma~\ref{lem:double} with $t=0$, some layer $G_j[U]$ is
empty. Every edge of $G_j$ therefore has at least one end in
$V\setminus U$, so $e(G_j)\le n(n-|U|)\le40s$.

It remains to construct $\mathcal H$. In Case~1 with a pair of
multiplicity three in $U$, we have already obtained type~\textup{(A)}
on $U$. In all other cases we have found an index $j$ such that
$G_j[U]$ is empty. For this index,
\[
 \sum_{i\ne j}\bigl(t_p(|U|)-e(G_i[U])\bigr)
 =2t_p(|U|)-W(\mathcal G[U])\le s(U)\le s.
\]
The first inequality follows from $M_r(|U|)\ge2t_p(|U|)$, and
the second holds because each deletion decreases $s(U)$.
Both summands are nonnegative by Tur\'an's theorem, so each is
at most $s$. Applying Lemma~\ref{lem:balance} separately to the
two layers gives a system of type~\textup{(B)} on $U$ after
$O_r(|U|\sqrt{s})$ changes. The two partitions need not coincide.

In both cases, extend the resulting system on $U$ to $V$ one
vertex at a time. In type~\textup{(A)}, place each new vertex in
a smallest part of the common bipartition. In type~\textup{(B)},
do this independently in the two Tur\'an partitions and keep
$H_j$ empty. In each nonempty layer join the new vertex to all
vertices outside its part and to none in its part. Adding a vertex
to a smallest part preserves balance, so $\mathcal H$ has the
required type. Only pairs with at least
one vertex in $V\setminus U$ require further changes. There are at
most $n(n-|U|)$ such pairs, each counted in at most three layers.
Hence the additional cost is at most $3n(n-|U|)$. In Case~1 this
is at most $3n\sqrt{s}$. In Case~2 it is at most
$3n(40s/n)=120s\le120n\sqrt{s}$ since $\sqrt{s}\le n$. Together with
the $O_r(|U|\sqrt{s})$ changes on $U$, this proves
\eqref{eq:stability-bound}. In Case~2 the index $j$ for which $H_j$ is empty
is precisely the one for which we proved $e(G_j)\le40s$. Taking
$C_r$ large enough to cover all the bounds above proves \textup{(iii)}
as well.

We now show that the order $n\sqrt{s}$ in
\eqref{eq:stability-bound} is best possible.
For any two graphs $F,H$ on $V$, a single edge change at $v$
alters its degree by one. Hence at least $|d_F(v)-d_H(v)|$ edges
of $E(F)\mathbin{\triangle} E(H)$ are incident with $v$. Summing over all vertices counts each such
edge twice, so
\begin{equation}\label{eq:degree-distance}
 |E(F)\mathbin{\triangle} E(H)|\ge\frac12\sum_{v\in V}|d_F(v)-d_H(v)|.
\end{equation}

Suppose first that $r\in\{4,5\}$. Let $n$ be even and take all
three layers to be the same complete bipartite graph with parts of
sizes $n/2+t$ and $n/2-t$, where $t$ is an integer with
$1\le t\le n/4$. This system is admissible and
$s=3t_2(n)-3(n/2+t)(n/2-t)=3t^2$.
In any system of type~\textup{(A)}, each vertex has degree $n/2$
in each layer. In our construction its degree is $n/2\pm t$.
Thus \eqref{eq:degree-distance} shows that at least $nt/2$
changes are needed in each layer to obtain type~\textup{(A)}.
When $r=5$, a system of type~\textup{(B)} is also allowed, but
obtaining such a system requires deleting every edge of one layer.
Since $t\le n/4$, this costs $n^2/4-t^2\ge3n^2/16\ge nt/2$ changes.
In either case at least $nt/2=n\sqrt{s}/(2\sqrt3)$ changes are needed.

Suppose now that $r\ge6$. Let $n=pq$ and take $G_1=G_2$ to be
the complete $p$-partite graph with part sizes $q+t,q-t,q,\ldots,q$,
where $t$ is an integer with $1\le t\le q/2$. Let $G_3$ be empty.
The first two layers are $p$-partite and the third is empty, so
the system is admissible. The sum of the squares of the part sizes
exceeds that for $T_p(n)$ by $(q+t)^2+(q-t)^2-2q^2=2t^2$.
Thus each nonempty layer has $t_p(n)-t^2$ edges, and $s=2t^2$.

In a system $\mathcal H$ of type~\textup{(B)}, only one layer is
empty. Thus even if $H_3$ is nonempty, at least one of $H_1,H_2$,
say $H_i$, is a copy of $T_p(n)$. Every vertex of
$H_i$ has degree $n-q$, whereas the $2q$ vertices in the two
unequal parts of $G_i$ have degrees $n-q-t$ or $n-q+t$.
By \eqref{eq:degree-distance},
$|E(G_i)\mathbin{\triangle} E(H_i)|\ge(2q)t/2=qt=n\sqrt{s}/(p\sqrt2)$.
In both constructions we may choose $t=o(n)$, so the lower bounds
hold even when $s=o(n^2)$.

Finally, fix $r\ge6$ and let $v\in V$. Take $G_1$ and $G_2$ to be
the same copy of $T_p(n-1)$ on $V\setminus\{v\}$ with $v$ added as
an isolated vertex, and let $G_3$ be the star with centre $v$ and
leaf set $V\setminus\{v\}$. All three layers are $K_r$-free.
A rainbow triangle would use an edge of $G_3$ and hence a second
edge at $v$ in $G_1$ or $G_2$, which is impossible. Thus the
system is admissible. Using Theorem~\ref{thm:equality} and the
identity $t_p(n)-t_p(n-1)=n-\lceil n/p\rceil$ from Case~2, we get
\[
 s=2t_p(n)-2t_p(n-1)-(n-1)
  =n+1-2\lceil n/p\rceil
  =(1-2/p)n+O(1).
\]
Since $p=r-1\ge5$, we have $s=\Theta(n)$, so $s=o(n^2)$. Also,
$t_p(n-1)\ge t_2(n-1)=\lfloor(n-1)^2/4\rfloor>n-1$ for $n\ge6$.
Consequently, $\min_{1\le i\le3}e(G_i)=e(G_3)=n-1=\Theta(s)$.
Thus for every choice of $\mathcal H$ of type~\textup{(B)}, the index
$j$ of its empty layer satisfies $e(G_j)\ge n-1$. This proves
that the order $s$ in \textup{(iii)} is best possible.
\end{proof}

\section*{Acknowledgements}
The research of Fei Huang is supported by Natural Science Foundation of Henan Province (Nos. 262300421874 and 252300420303).
The research of Ruifang Liu is supported by the National Natural Science Foundation of China (No.  12371361) and Distinguished Youth Foundation of Henan Province (No. 242300421045).


\begin{thebibliography}{99}

\bibitem{Aharoni}
R.~Aharoni, M.~DeVos, S.~Gonz\'alez Hermosillo de la Maza, A.~Montejano
and R.~\v{S}\'amal,
A rainbow version of Mantel's theorem,
\emph{Advances in Combinatorics} (2020), Article~2.

\bibitem{ChakrabortiEtAl}
D.~Chakraborti, J.~Kim, H.~Lee, H.~Liu and J.~Seo,
On a rainbow extremal problem for color-critical graphs,
\emph{Random Structures \& Algorithms} \textbf{64} (2024), 460--489.

\bibitem{DiwanMubayi}
A.~Diwan and D.~Mubayi,
Tur\'an's theorem with colors,
unpublished manuscript, 12 July 2006.
Available at \url{https://www.math.cmu.edu/~mubayi/papers/webturan.pdf}.

\bibitem{FMRdensity}
V.~Falgas-Ravry, K.~Markstr\"om and E.~R\"aty,
Rainbow variations on a theme by Mantel: extremal problems for Gallai
colouring templates,
\emph{Combinatorica} \textbf{44} (2024), 977--1010.

\bibitem{FMRdegree}
V.~Falgas-Ravry, K.~Markstr\"om and E.~R\"aty,
Minimum-degree conditions for rainbow triangles,
\emph{Journal of Graph Theory} \textbf{107} (2024), 298--329.

\bibitem{Frankl}
P.~Frankl,
Graphs without rainbow triangles,
preprint (2022).
\href{https://arxiv.org/abs/2203.07768}{arXiv:2203.07768}.

\bibitem{Furedi}
Z.~F\"uredi,
A proof of the stability of extremal graphs, Simonovits' stability
from Szemer\'edi's regularity,
\emph{Journal of Combinatorial Theory, Series B} \textbf{115} (2015), 66--71.

\bibitem{Gallai}
T.~Gallai,
Transitiv orientierbare Graphen,
\emph{Acta Mathematica Academiae Scientiarum Hungaricae}
\textbf{18} (1967), 25--66.

\bibitem{GerbnerPatkos}
D.~Gerbner and B.~Patk\'os,
Generalized Tur\'an results for intersecting cliques,
\emph{Discrete Mathematics} \textbf{347} (2024), 113710.

\bibitem{HeEtAl}
Z.~He, P.~Frankl, E.~Gy\H{o}ri, Z.~Lv, N.~Salia, C.~Tompkins, K.~Varga
and X.~Zhu,
Extremal results for graphs avoiding a rainbow subgraph,
\emph{The Electronic Journal of Combinatorics} \textbf{31} (2024), \#P1.28.

\bibitem{KSSV}
P.~Keevash, M.~Saks, B.~Sudakov and J.~Verstra\"ete,
Multicolour Tur\'an problems,
\emph{Advances in Applied Mathematics} \textbf{33} (2004), 238--262.

\bibitem{LiMaZheng}
X.~Li, J.~Ma and Z.~Zheng,
On the multicolor Tur\'an conjecture for color-critical graphs,
\emph{Canadian Journal of Mathematics} (2025), First View, 1--31.

\bibitem{LuMaPeng}
H.~Lu, X.~Ma and X.~Peng,
Rainbow matchings in $K_{r+1}$-free graphs,
preprint (2026).
\href{https://arxiv.org/abs/2611.26280}{arXiv:2611.26280}.

\bibitem{Mantel}
W.~Mantel,
Problem 28,
\emph{Wiskundige Opgaven} \textbf{10} (1907), 60--61.

\bibitem{Simonovits}
M.~Simonovits,
A method for solving extremal problems in graph theory, stability problems,
in \emph{Theory of Graphs} (Proceedings of the Colloquium, Tihany, 1966),
Academic Press, New York (1968), pp.~279--319.

\bibitem{SunWangWei}
W.~Sun, G.~Wang and L.~Wei,
Transversal structures in graph systems: a survey,
in \emph{Sum(m)it280}, Bolyai Society Mathematical Studies, vol.~32,
Springer, Cham (2026), pp.~355--384.

\bibitem{Turan}
P.~Tur\'an,
On an extremal problem in graph theory (in Hungarian),
\emph{Matematikai \'es Fizikai Lapok} \textbf{48} (1941), 436--452.

\bibitem{Zykov}
A.~A.~Zykov,
On some properties of linear complexes,
\emph{Matematicheskii Sbornik (N.S.)} \textbf{24(66)} (1949), 163--188.

\end{thebibliography}
\end{document}